\documentclass[nolineno,a4paper,USenglish,numberwithinsect]{socg-lipics-v2021}
\usepackage{mathtools}
\usepackage{mathrsfs}
\usepackage{bm}
\usepackage{tikz-cd}
\usepackage{booktabs}
\usepackage{microtype}

\newcommand{\SocgLineCheckpoint}[1]{%
  \par\typeout{SOCG-CHECKPOINT #1: \number\numexpr\value{linenumber}-1\relax}%
}

\let\socgOriginalEnumerate\enumerate
\let\socgOriginalEndEnumerate\endenumerate
\ExplSyntaxOn
\RenewDocumentEnvironment{enumerate}{o}
  {
    \IfNoValueTF{#1}
      {\socgOriginalEnumerate}
      {
        \tl_if_in:nnTF {#1} {label=}
          {
            \socgOriginalEnumerate[({A}1)]
            \expandafter\def\csname p@enumi\endcsname{A}
          }
          {\socgOriginalEnumerate[#1]}
      }
  }
  {\socgOriginalEndEnumerate}
\ExplSyntaxOff

\newcommand{\diam}{\operatorname{diam}}

\newcommand{\R}{\mathbb{R}}
\newcommand{\Fl}{\mathrm{Flood}}
\newcommand{\Al}{\mathrm{Alpha}}
\newcommand{\Del}{\mathrm{Del}}
\newcommand{\dd}{\mathrm{d}}

\newcommand{\fF}{f_{\Fl}}
\newcommand{\fA}{f_{\Al}}
\newcommand{\dgm}{\mathrm{dgm}}
\newcommand{\conv}{\mathrm{conv}}
\newcommand{\aff}{\mathrm{aff}}

\newcommand{\dual}[1]{#1^{\dagger}}

\newcommand{\argmaxop}{\operatorname*{arg\,max}}
\newcommand{\argminop}{\operatorname*{arg\,min}}

\title{Persistent Homology of Full Flood Complexes}
\titlerunning{Persistent Homology of Full Flood Complexes}
\author{Marco Campos}{Department of Mathematics, University of Houston, Houston, TX, USA}{mcampos7@cougarnet.uh.edu}{}{}
\author{William Ott}{Department of Mathematics, University of Houston, Houston, TX, USA}
       {william.ott.math@gmail.com}{}{}
\authorrunning{M. Campos and W. Ott}
\Copyright{Marco Campos and William Ott}


\hideLIPIcs
\EventShortTitle{}

\begin{document}

\maketitle

\begin{abstract}
The Flood complex was introduced to approximate the persistent homology of large point clouds in low ambient dimension.
We study full Flood, where every point is also a landmark, for finite point clouds $X\subset\R^d$ in general position, with $d\ge2$.
We give a four-point configuration in $\R^3$ showing that the planar homotopy equivalence between full Flood and Alpha does not extend to higher dimensions.
Nevertheless, we prove that full Flood persistence splits naturally as the direct sum of Alpha persistence and the relative persistence of the pair, accounting for the additional intervals.
Using the geometry of Delaunay fibers and discrete Morse theory, we prove that these additional intervals can occur only in degrees $1,\ldots,d-2$.
We also derive a bottleneck bound from the filtration values on Delaunay fibers, together with a geometric upper bound.
We use this bound to generalize the planar approximation guarantee for landmark Flood to point clouds of arbitrary dimension.
\end{abstract}
\SocgLineCheckpoint{abstract}

\section{Introduction}\label{sec:intro}
Let $X\subset\R^d$ be a finite point cloud, and let $X_r=\bigcup_{x\in X}B_r(x)$ be the union of closed radius-$r$ balls centered at its points.
The Alpha complex $\Al_r(X)$ is the nerve of these balls intersected with their corresponding Voronoi cells, and its geometric realization is homotopy equivalent to $X_r$~\cite[Theorem~3.2(i)]{edelsbrunner1995union}.
The Alpha filtration is supported on the Delaunay complex $\Del(X)$, whose size can make persistent-homology computations expensive for large point clouds.
One can reduce the computational cost by approximating Alpha persistence through subsampling, or by using alternative constructions such as the witness complex~\cite{deSilvaCarlsson2004witness}.

The \emph{Flood complex}~\cite{graf2025flood} combines landmarks with a geometric coverage criterion.
For a nonempty landmark set $L\subseteq X$, its simplices and filtration values are given by
\begin{equation}\label{eq:flooddef}
    \Fl_r(X,L)
    =\bigl\{\sigma\in\Del(L):|\sigma|\subseteq X_r\bigr\},
    \qquad
    \fF(\sigma)=\max_{p\in|\sigma|}\dd(p,X),
\end{equation}
where $|\sigma|$ is the geometric realization and
$\dd(p,X)=\min_{x\in X}\|p-x\|$.
Thus $\sigma$ enters Flood when $X_r$ covers $|\sigma|$. 
The same work also introduced a GPU implementation for Flood which samples simplices to handle millions of points in $\R^3$.
An ML application is shown in~\cite{geng2026learningtopologicalrepresentationsprotein} while a multiparameter extension appears in~\cite{clémot2026sublevelfloodbifiltrationscalable}.

When $L=X$, \emph{full Flood} and Alpha share the same Delaunay complex.
The authors in~\cite[Theorem~3]{graf2025flood} showed that when the point cloud in $\mathbb{R}^2$ is in general position, full Flood is homotopy equivalent to $X_r$ and conjectured a generalization of the homotopy equivalence to higher dimensions.
We provide a four-point counterexample in $\R^3$ in Section~\ref{sec:cex}. 

Despite this discrepancy, we show that full Flood preserves every Alpha persistence interval with unchanged birth and death times and at least the same multiplicity.
Take homology over a fixed field and write $A_r=|\Al_r(X)|$ and $F_r=|\Fl_r(X,X)|$.
The geometric inclusions $A_r\subseteq F_r\subseteq X_r$, together with the fact that $A_r\hookrightarrow X_r$ is a homotopy equivalence, give a natural splitting of the full Flood persistence into Alpha persistence and the relative persistence of the pair.

To control the additional intervals introduced by the relative persistence, we use the Delaunay fiber decomposition of Bauer--Edelsbrunner~\cite{bauer2017morse}.
We prove that for every non-singleton fiber $[E,\gamma]$, every maximizer of $d(\cdot,X)$ on $|\gamma|$ lies in a facet containing $E$.
For $d\ge2$, this allows for the construction of a simplicial collapse from full Flood onto a subcomplex containing Alpha whose simplices outside Alpha have dimension at most $d-2$.
Together with the natural splitting and agreement in degree zero, this gives
\[
H_i(F_\bullet)\cong
\begin{cases}
H_0(A_\bullet), & i=0,\\
H_i(A_\bullet)\oplus H_i(F_\bullet,A_\bullet), & 1\le i\le d-2,\\
H_i(A_\bullet), & i\ge d-1.
\end{cases}
\]
These isomorphisms commute with the maps induced by increasing the radius.
Additional intervals can therefore occur only in degrees $1,\ldots,d-2$.
In three dimensions, full Flood agrees with Alpha in degrees zero and two and can add intervals only in degree one.

After excluding fibers that admit a vertex refinement with equal Flood values in every pair, we associate to each remaining fiber a window of radii during which it is only partly present in full Flood.
Every additional interval lies in one connected component of the union $W_*$ of these windows.
Writing $\Lambda(X)$ for the length of the longest component, with $\Lambda(X)=0$ when $W_*=\varnothing$, we obtain, for every $i\ge0$,
\[
    d_B\!\left(\dgm_i(F_\bullet),\dgm_i(A_\bullet)\right)
    \le \frac{\Lambda(X)}2
    \le \frac{\rho_*(X)}2,
\]
where $d_B$ denotes the bottleneck distance and $\dgm_i$ denotes the degree-$i$ persistence diagram.
The quantity $\rho_*(X)$ is defined using the smallest enclosing balls of facets of the fiber tops and it bounds the death time of every additional interval, whereas $\Lambda(X)$ bounds its length.
The two barcodes therefore agree, including multiplicities, on intervals longer than $\Lambda(X)$.

For a nonempty landmark set $L\subseteq X$, combining the bottleneck bound on $L$ with fixed-landmark stability~\cite[Theorem~2]{graf2025flood} and Hausdorff stability of Alpha persistence gives
\[
    d_B\!\left(
        \dgm_i(\Fl_\bullet(X,L)),
        \dgm_i(\Al_\bullet(X))
    \right)
    \le 2d_H(X,L)+\frac{\Lambda(L)}2
    \le 2d_H(X,L)+\frac{\rho_*(L)}2.
\]
Here $d_H$ is the Hausdorff distance, and $\Lambda(L)$ and $\rho_*(L)$ are defined using full Flood on $L$.

% Discrete Morse theory also provides chain-complex decompositions~\cite[Theorem~2.1]{kozlov2005discrete} and persistence-preserving reductions through matchings compatible with a filtration~\cite[Theorem~4.3]{mischaikow2013morse}.
% Related uses of relative homology and persistence summands appear in the work of Landi and Scaramuccia~\cite{landi2022relative} and Turner, Robins, and Morgan~\cite{turner2024extended}.
% Here the geometric inclusions give the natural persistence splitting, and the Delaunay fiber geometry controls its relative summand.

% Section~\ref{sec:fibers} introduces the filtrations and proves the splitting theorem.
% Section~\ref{sec:cex} presents the four-point counterexample, whose detailed verification appears in Appendix~\ref{app:A}.
% Section~\ref{sec:codim_one} develops the fiber geometry and proves agreement in degrees at least $d-1$.
% Section~\ref{sec:geometric_bounds} derives the bottleneck bounds and Appendix~\ref{app:morse-background} recalls the discrete Morse definitions and collapse theorems used in the proofs.
\SocgLineCheckpoint{introduction}

\section{Full Flood and Alpha Persistence}\label{sec:fibers}
\subsection{Assumptions and notation}
\label{sec:assumptions}

Throughout, let $X\subset\R^d$ be finite and nonempty, with $d\ge1$, and let $\|\cdot\|$ be the Euclidean norm.
We use the general-position assumptions of Bauer--Edelsbrunner~\cite[Definition~4.2]{bauer2017morse}:
\begin{enumerate}[label=(A\arabic*), ref=A\arabic*, leftmargin=*]
    \item\label{ass:affine-independence}
    Every nonempty subset $P\subseteq X$ with $|P|\le d+1$ is affinely independent.
    \item\label{ass:circumsphere}
    For every such subset $P$, no point of $X\setminus P$ lies on the smallest circumsphere of $P$.
\end{enumerate}
Here the smallest circumsphere of $P$ is the unique sphere through $P$ whose center lies in $\aff P$.
For $p\in\R^d$ and $r\ge0$, write
\[
    \dd(p,X)=\min_{x\in X}\|p-x\|,
    \qquad
    B_r(p)=\{z\in\R^d:\|z-p\|\le r\},
\]
and let $S(p,r)=\{z\in\R^d:\|z-p\|=r\}$.
The union of sensing balls is
\[
    X_r=\bigcup_{x\in X}B_r(x)
       =\{p\in\R^d:\dd(p,X)\le r\}.
\]
We identify a simplex $\sigma$ with its vertex set and write $|\sigma|=\conv\sigma$ for its geometric realization.
For a simplicial complex $K$, its geometric realization is written as $|K|=\bigcup_{\sigma\in K}|\sigma|$.

All homology is taken with coefficients in a fixed field $\Bbbk$, which we omit from the notation.
We use singular homology throughout, which is naturally isomorphic to simplicial homology for geometric realizations of simplicial complexes and their subcomplexes~\cite[Theorem~2.27]{hatcher2002algebraic}.

\subsection{Delaunay duality and the Alpha filtration}
\label{sec:alpha-filtration}

For $x\in X$, its Voronoi cell is $V_x=\{z\in\R^d:\|z-x\|\le\|z-y\|\text{ for every }y\in X\}.$
The Delaunay complex $\Del(X)$ is the nerve of these cells.
A nonempty subset $\sigma\subseteq X$ belongs to $\Del(X)$ when its dual face $\dual{\sigma}
    =\bigcap_{x\in\sigma}V_x
    =\{z\in\R^d:\|z-x\|=\dd(z,X)\text{ for every }x\in\sigma\}$ is nonempty.
Under these assumptions, $\Del(X)$ is a geometric simplicial complex in $\R^d$.
Every $z\in\dual{\sigma}$ is the center of an \emph{empty circumsphere} through the vertices of $\sigma$ whose interior contains no point of $X$.
The Alpha value and center of $\sigma$ are
\begin{equation}\label{eq:alpha-value}
    \fA(\sigma)=\min_{z\in\dual{\sigma}}\dd(z,X),
    \qquad
    q(\sigma)=\argminop_{z\in\dual{\sigma}}\dd(z,X).
\end{equation}
The minimizer $q(\sigma)$ exists and is unique.
If $\varnothing\ne\tau\subseteq\sigma$, then $\dual{\sigma}\subseteq\dual{\tau}$, so $\fA(\tau)\le\fA(\sigma)$.
Consequently, the sublevel complexes
\[
    \Al_r(X)=\{\sigma\in\Del(X):\fA(\sigma)\le r\}
\]
form a filtration.
Equivalently, $\Al_r(X)$ is the nerve of the restricted Voronoi balls $C_x(r)=V_x\cap B_r(x)$ with $x\in X$, which form a finite closed convex cover of $X_r$.

\subsection{Full Flood and the geometric inclusions}
\label{sec:flood-filtration}

Throughout this work, we will use the full Flood complex defined in Equation ~\ref{eq:flooddef} and write $\Fl_r(X)=\Fl_r(X,X)$.
For each nonempty $\sigma\in\Del(X)$, the full Flood value is
\[
    \fF(\sigma)=\max_{p\in|\sigma|}\dd(p,X).
\]
The maximum exists because $|\sigma|$ is compact and $\dd(\,\cdot\,,X)$ is continuous.
For $\varnothing\ne\tau\subseteq\sigma$, the inclusion $|\tau|\subseteq|\sigma|$ gives $\fF(\tau)\le\fF(\sigma)$.
Thus
\[
    \Fl_r(X)
    =\{\sigma\in\Del(X):\fF(\sigma)\le r\}
    =\{\sigma\in\Del(X):|\sigma|\subseteq X_r\}
\]
is a filtration.
The following was proven in \cite{graf2025flood} but we include our proof for completeness.

\begin{lemma}\label{lem:geometric-inclusions}
For every nonempty $\sigma\in\Del(X)$, we have $\fF(\sigma)\le\fA(\sigma)$ with equality if and only if $q(\sigma)\in |\sigma|$.
Writing
\[
    A_r=|\Al_r(X)|,
    \qquad
    F_r=|\Fl_r(X)|,
\]
we obtain the inclusions on the geometric realizations: $A_r\subseteq F_r\subseteq X_r$ for $r\geq0$.
\end{lemma}

\begin{proof}
Write $\sigma=\{x_0,\ldots,x_k\}$, $q=q(\sigma)$, and $R=\fA(\sigma)$.
All vertices of $\sigma$ lie on $S(q,R)$.
For $p\in|\sigma|$, choose barycentric coordinates $p=\sum_{i=0}^k\lambda_i x_i, \lambda_i\ge0, \sum_{i=0}^k\lambda_i=1.$
Since $\sum_i\lambda_i(q-x_i) = q \cdot (\sum_i \lambda_i)  - \sum_i \lambda_i x_i = q- p$, expanding the following expression gives
\begin{align*}
    \sum_i\lambda_i\|p-x_i\|^2
    &=\sum_i\lambda_i\bigl(\|p-q\|^2+\|q-x_i\|^2
      +2\langle p-q,q-x_i\rangle\bigr)\\
    &=\sum_i\lambda_i\|p-q\|^2
      +\sum_i\lambda_i\|q-x_i\|^2
      +2\left\langle p-q,\sum_i\lambda_i(q-x_i)\right\rangle\\
    &=\|p-q\|^2+R^2+2\langle p-q,q-p\rangle = \|p-q\|^2 + R^2 - 2\|p-q\|^2\\
    &=R^2-\|p-q\|^2.
\end{align*}
For each $i$, we have $\dd(p,X)^2\le\|p-x_i\|^2$.
Taking the weighted average therefore gives
\begin{equation}\label{eq:pointwise-alpha-flood}
\begin{aligned}
    \dd(p,X)^2 &=\min_{x\in X}\|p-x\|^2 =\left(\sum_i\lambda_i\right)\min_{x\in X}\|p-x\|^2 =\sum_i\lambda_i\left(\min_{x\in X}\|p-x\|^2\right)\\
    &\le\sum_i\lambda_i\|p-x_i\|^2=R^2-\|p-q\|^2\le R^2.
\end{aligned}
\end{equation}

Maximizing over $p\in|\sigma|$ proves $\fF(\sigma)\le\fA(\sigma)$, and hence $\Al_r(X)\subseteq\Fl_r(X)$.
If $\fF(\sigma)=R$, then any maximizer $p_*\in|\sigma|$ satisfies
$R^2=\dd(p_*,X)^2\le R^2-\|p_*-q\|^2$, so $p_*=q$ and $q\in|\sigma|$.
Conversely, if $q\in|\sigma|$, then $\dd(q,X)=R$, so $\fF(\sigma)=R$.
The inclusion $F_r\subseteq X_r$ follows directly from the definition of Flood.
\end{proof}

The inclusion $A_r\hookrightarrow X_r$ is a homotopy equivalence by~\cite[Section~3 and Theorem~3.2(i)]{edelsbrunner1995union} and~\cite[Section~2.4, pp.~20--21]{morozov2008homological} and induces an isomorphism $H_i(A_r)\to H_i(X_r)$.
For $0\le r\le s$, $A_r\hookrightarrow A_s\hookrightarrow X_s$ and $A_r\hookrightarrow X_r\hookrightarrow X_s$ both send each point of $A_r$ to that same point in $X_s$.
Applying $H_i$ to these maps shows that the induced isomorphisms commute with the persistence maps from radius $r$ to radius $s$.
Thus the inclusion-induced isomorphisms identify Alpha persistence with the persistence of $X_r$.

\subsection{Persistent homology splitting}
\label{sec:persistent-splitting}

Set $A_r=F_r=X_r=\varnothing$ for $r<0$.
Inclusions of pairs define the relative persistence module $H_i(F_\bullet,A_\bullet)$.
The absolute and relative modules are pointwise finite-dimensional and change only at simplex values of $\fA$ or $\fF$.
Since the complexes are finite and the sublevels are closed, their barcodes are finite multisets of intervals $[b,e)$ or $[b,\infty)$ with finite endpoints and unique multiplicities~\cite[Theorem~1.1]{crawley2015decomposition}.
Let $\dgm_i(F_\bullet,A_\bullet)$ be the relative diagram.

\begin{theorem}[Alpha--Flood splitting]
\label{thm:splitting}
For every $i\ge0$, the geometric inclusions determine an isomorphism of persistence modules
\begin{equation}\label{eq:persistent-splitting}
    H_i(F_\bullet)
    \cong H_i(A_\bullet)\oplus H_i(F_\bullet,A_\bullet).
\end{equation}
Consequently, as multisets and including essential intervals,
\begin{equation}\label{eq:relative-diagram-splitting}
    \dgm_i(F_\bullet)
    =\dgm_i(A_\bullet)\sqcup\dgm_i(F_\bullet,A_\bullet).
\end{equation}
Moreover, $H_0(F_r,A_r)=0$ for every $r$, so the degree-zero persistence diagrams match.
\end{theorem}

\begin{proof}
(\emph{Splitting the homology groups.})
For $r\ge0$, the inclusions in Lemma~\ref{lem:geometric-inclusions} induce maps
\[
\begin{tikzcd}[column sep=large, row sep=large]
    H_i(A_r)\arrow[r,"a_{r,i}"]\arrow[dr,"c_{r,i}"',"\cong"]
    &H_i(F_r)\arrow[d,"b_{r,i}"]\\
    &H_i(X_r).
\end{tikzcd}
\]
The composite $c_{r,i}=b_{r,i}a_{r,i}$ is an isomorphism, so $a_{r,i}$ is injective and $b_{r,i}$ is surjective.
For $i\ge1$, the long exact sequence of the pair contains
\[
\begin{aligned}
    H_i(A_r)&\xrightarrow{a_{r,i}}H_i(F_r)
    \xrightarrow{q_{r,i}}H_i(F_r,A_r)\xrightarrow{\partial}H_{i-1}(A_r)
    \xrightarrow{a_{r,i-1}}H_{i-1}(F_r).
\end{aligned}
\]
Since $a_{r,i-1}$ is injective, exactness gives $\operatorname{im}\partial=\ker a_{r,i-1}=0$.
Thus $\partial=0$, so $q_{r,i}$ is surjective and $\ker q_{r,i}=\operatorname{im}a_{r,i}$.
For $i=0$, the ordinary relative sequence ends with
\[
    H_0(A_r)\xrightarrow{a_{r,0}}H_0(F_r)
    \xrightarrow{q_{r,0}}H_0(F_r,A_r)\longrightarrow0.
\]
Exactness again gives surjectivity of $q_{r,0}$ and $\ker q_{r,0}=\operatorname{im}a_{r,0}$.
We therefore obtain a short exact sequence in every degree:
\[
    0\longrightarrow H_i(A_r)
    \xrightarrow{a_{r,i}}H_i(F_r)
    \xrightarrow{q_{r,i}}H_i(F_r,A_r)
    \longrightarrow0.
\]
Fix $i$ and suppress the degree index on these maps.
Define
\[
    p_r=c_r^{-1}b_r:H_i(F_r)\longrightarrow H_i(A_r).
\]
Then $p_ra_r=c_r^{-1}b_ra_r=c_r^{-1}c_r=\operatorname{id}$.
The splitting lemma~\cite[p.~147]{hatcher2002algebraic} gives the isomorphism
\begin{equation}\label{eq:relative-splitting-map}
    \Phi_r:H_i(F_r)\longrightarrow H_i(A_r)\oplus H_i(F_r,A_r),
    \qquad
    \Phi_r(z)=(p_rz,q_rz).
\end{equation}
\medskip
(\emph{Compatibility with increasing the radius.})
For $0\le r\le s$, let $\alpha_{r,s}$, $\varphi_{r,s}$, and $\upsilon_{r,s}$ be the maps induced by increasing radius in Alpha, Flood, and the unions of balls, respectively.
The geometric inclusions commute, so $b_s\varphi_{r,s}=\upsilon_{r,s}b_r$, and $c_s\alpha_{r,s}=\upsilon_{r,s}c_r$.
Since $c_r$ and $c_s$ are invertible, the second identity gives $c_s^{-1}\upsilon_{r,s}=\alpha_{r,s}c_r^{-1}$.
It follows that
\[
    p_s\varphi_{r,s}
    =c_s^{-1}b_s\varphi_{r,s}
    =c_s^{-1}\upsilon_{r,s}b_r
    =\alpha_{r,s}c_r^{-1}b_r
    =\alpha_{r,s}p_r.
\]
These compatibility relations are summarized by the diagram
\[
\begin{tikzcd}[column sep=large, row sep=large]
    H_i(A_r)
        \arrow[r, shift left=0.7ex, "a_r"]
        \arrow[rr, bend left=20, "c_r"]
        \arrow[d, "\alpha_{r,s}"']
    &H_i(F_r)
        \arrow[l, shift left=0.7ex, "p_r"]
        \arrow[r, "b_r"]
        \arrow[d, "\varphi_{r,s}"]
    &H_i(X_r)\arrow[d, "\upsilon_{r,s}"]\\
    H_i(A_s)
        \arrow[r, shift left=0.7ex, "a_s"]
        \arrow[rr, bend right=20, "c_s"']
    &H_i(F_s)
        \arrow[l, shift left=0.7ex, "p_s"]
        \arrow[r, "b_s"]
    &H_i(X_s).
\end{tikzcd}
\]
Let $\rho_{r,s}:H_i(F_r,A_r)\to H_i(F_s,A_s)$ be the map induced by the inclusion of pairs.
Naturality of relative homology gives the commutative square
\[
\begin{tikzcd}[column sep=large, row sep=large]
    H_i(F_r)\arrow[r,"q_r"]\arrow[d,"\varphi_{r,s}"']
    &H_i(F_r,A_r)\arrow[d,"\rho_{r,s}"]\\
    H_i(F_s)\arrow[r,"q_s"]
    &H_i(F_s,A_s).
\end{tikzcd}
\]
Thus $q_s\varphi_{r,s}=\rho_{r,s}q_r$.
Combining the two component identities yields
\[
    (\alpha_{r,s}\oplus\rho_{r,s})\Phi_r(z)
    =(p_s\varphi_{r,s}z,q_s\varphi_{r,s}z)
    =\Phi_s(\varphi_{r,s}z).
\]
This implies that the following square commutes.
\begin{equation}\label{eq:relative-splitting-naturality}
\begin{tikzcd}[column sep=large, row sep=large]
    H_i(F_r)\arrow[r,"\Phi_r","\cong"']\arrow[d,"\varphi_{r,s}"']
    &H_i(A_r)\oplus H_i(F_r,A_r)\arrow[d,"\alpha_{r,s}\oplus\rho_{r,s}"]\\
    H_i(F_s)\arrow[r,"\Phi_s","\cong"']
    &H_i(A_s)\oplus H_i(F_s,A_s)
\end{tikzcd}
\end{equation}
For $r<0$, all source groups are zero, so compatibility is given.
The maps $\Phi_r$ give the persistence-module isomorphism in \eqref{eq:persistent-splitting}.
By uniqueness of interval multiplicities~\cite[Section~1]{crawley2015decomposition}, isomorphic persistence modules have identical persistence diagrams.
Taking a direct sum adds the multiplicities of each interval, giving \eqref{eq:relative-diagram-splitting}.

\emph{Degree-zero homology.}
For $i=0$, the ordinary relative sequence ends with
\[
H_0(A_r) \xrightarrow{a_{r,0}} H_0(F_r) \xrightarrow{q_{r,0}} H_0(F_r,A_r) \longrightarrow 0.
\]
For $r\ge0$, every component of $F_r$ contains a vertex of $A_r$, so $a_{r,0}$ is surjective and thus an isomorphism since the inclusions established injectivity. 
Exactness in degree zero gives
$H_0(F_r,A_r)=0$. 
For $r<0$ all groups vanish.
\end{proof}

Full Flood retains every Alpha interval and adds the intervals of
$H_i(F_\bullet,A_\bullet)$, which we call \emph{additional intervals}.
These may be new intervals or further copies of Alpha intervals.
The restriction of $q_r$ gives an isomorphism
\[
q_r|_{\ker b_r}\colon
\ker\bigl(b_r\colon H_i(F_r)\to H_i(X_r)\bigr)
\xrightarrow{\;\cong\;}
H_i(F_r,A_r).
\]
Thus the additional persistence records the Flood homology classes that vanish under inclusion into the union of sensing balls.
Every additional interval has finite death time.
In particular, if $R_*= \max_{\sigma\in\Del(X)}\fA(\sigma),$ then $\Al_r(X)=\Fl_r(X)=\Del(X)$ for every $r\ge R_*$, so $H_i(F_r,A_r)=0$.
The remaining sections study when these relative modules vanish.

\begin{remark}[Delaunay--\v{C}ech]\label{rem:delcech}
Let $\rho(\sigma)$ be the radius of the smallest ball enclosing $\sigma \in \mathrm{Del}(X)$.
The empty sphere of radius $f_{\mathrm{Alpha}}(\sigma)$ centered at $q(\sigma)$ encloses $\sigma$. 
If $c$ is the center of the smallest enclosing ball and $p = \sum_{x \in \sigma} \lambda_x x \in |\sigma|$, the expansion in the proof of Lemma~2.1 with $c$ in place of $q$ gives $\mathrm{d}(p,X)^2 \le \sum_{x \in \sigma} \lambda_x \|x - c\|^2 - \|p - c\|^2 \le \rho(\sigma)^2$.
Hence $f_{\mathrm{Flood}} \le \rho \le f_{\mathrm{Alpha}}$, so the complex $\mathrm{Del\check{C}ech}_r(X) = \{\sigma \in \mathrm{Del}(X) : \rho(\sigma) \le r\}$
\cite{bauer2017morse, clémot2026delaunayripsfiltrationstudyalgorithm} satisfies $\mathrm{Alpha}_r(X) \subseteq \mathrm{Del\check{C}ech}_r(X) \subseteq \mathrm{Flood}_r(X)$.
Since $\mathrm{Del\check{C}ech}_r(X) \searrow \mathrm{Alpha}_r(X)$ for every $r$ \cite[Theorem~5.10]{bauer2017morse}, our results, including the counterexample of Section~3, hold with Delaunay--\v{C}ech in place of Alpha. 
Although full Flood and Delaunay--\v{C}ech look alike, the Delaunay--\v{C}ech value depends only on the vertices of $\sigma$ while Flood measures coverage from all of $X_r$, which is what gives the fixed-landmark stability of~\cite[Theorem~2]{graf2025flood}.
\end{remark}
\SocgLineCheckpoint{splitting}

\section{A Counterexample to the Homotopy Equivalence}\label{sec:cex}
\begin{figure}[t]
    \centering
    \includegraphics[width=\linewidth]{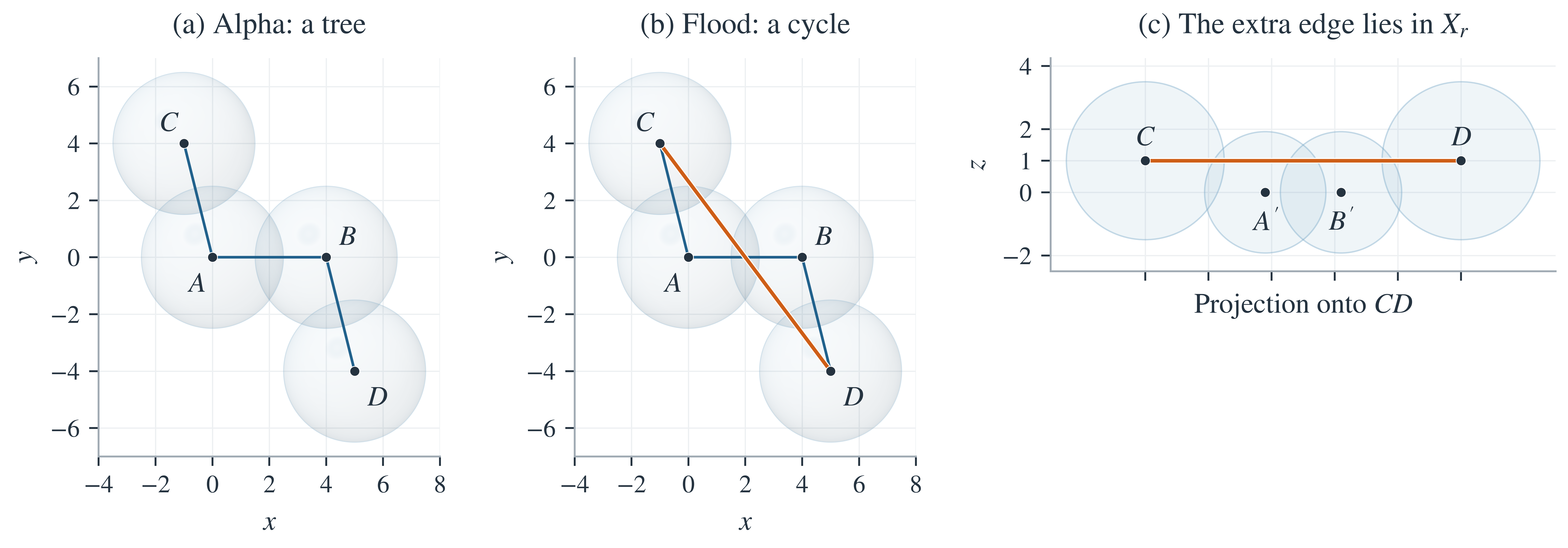}
    \caption{
The four-point counterexample at radius $r=5/2$.
(a)--(b) Orthogonal projections of the complexes and sensing balls
onto the $xy$-plane. The path $C-A-B-D$ in (a) is both the Alpha
and the \v{C}ech complex at this radius. Full Flood adds the edge
$CD$ in (b), closing the path into a cycle.
(c) Sections of the sensing balls by the vertical plane $4x+3y=8$
containing $CD$. The four disks together cover $CD$.
    }
    \label{fig:flood-counterexample-section}
    \label{fig:lifted-z-balls}
\end{figure}

% In this section, we give a four-point configuration in $\R^3$ for which Alpha is contractible while full Flood is a cycle at the same radius.
% This provides a counterexample to the higher-dimensional extension of the planar homotopy equivalence conjectured by Graf et al.~\cite[Section~3.2, following Theorem~3]{graf2025flood}.

% \subsection{A four-point configuration}
% \label{sec:four-point-counterexample}

In this section, we give a configuration for which full Flood and the \v{C}ech complex $\check{C}_r(X)$, the nerve of the balls $B_r(x)$ with $x \in X$, are not homotopy equivalent. 
Since $|\check{C}_r(X)|$ and $|\mathrm{Alpha}_r(X)|$ are both homotopy equivalent to the union of balls $X_r$ by the nerve theorem, this also gives a counterexample for Alpha.
Take
\begin{equation}\label{eq:four-point-configuration}
    A=(0,0,0),\qquad B=(4,0,0), \qquad C=(-1,4,1),\qquad D=(5,-4,1),
\end{equation}
and set $X=\{A,B,C,D\}$ and $r=5/2$.
We abbreviate simplices by listing their vertices, so $CD=\{C,D\}$ and $ABCD=X$.
The projected path $C-A-B-D$ has the shape of a Z in the $xy$-plane.
Its proposed closing edge $CD$ crosses $AB$ in that projection, which would prevent both from being edges of a planar Delaunay triangulation.
Here $CD$ lies at height one and $AB$ at height zero, so the two segments are disjoint in $\R^3$.
All four points span a Delaunay tetrahedron, making $CD$ available as an edge.
At the chosen radius, the sensing balls cover this edge and close a cycle in Flood without adding a triangular filling.
Figure~\ref{fig:flood-counterexample-section} visualizes the counterexample.
The proof is given in Appendix~\ref{app:A}.

\begin{proposition}\label{prop:four-point-counterexample}
Let $X$ be the configuration in \eqref{eq:four-point-configuration},
and let $r=5/2$. Then $X$ satisfies the standing general-position
assumptions. The \v{C}ech complex $\check{C}_r(X)$ is the path
$C-A-B-D$, and the full Flood complex $\Fl_r(X)$ is the cycle
$C-A-B-D-C$. Consequently, $X_r$ is contractible and
$|\Fl_r(X)|$ is homeomorphic to $S^1$.
\end{proposition}
\SocgLineCheckpoint{counterexample}

\section{Fiber Geometry and Collapses}\label{sec:codim_one}
The splitting theorem identifies the discrepancy between Alpha and full Flood with relative persistence.
We now use the geometry of Delaunay fibers to identify the degrees in which this relative persistence must vanish.

\subsection{Delaunay fibers}
\label{sec:fiber-decomposition}

We use Bauer--Edelsbrunner's~\cite{bauer2017morse} unweighted Delaunay construction with excluded set $X$, selective complex $\Del_r(X,X)=\Al_r(X)$, and squared-radius function $s_X=\fA^2$.

\begin{definition}[Fibers]\label{def:fiber}
For an Alpha center $q$, the radius is $R_\phi=\dd(q,X)$ and the \emph{fiber over $q$} is $\phi(q)=\{\sigma\in\Del(X):q(\sigma)=q\}.$
\end{definition}

Fix a fiber $\phi=\phi(q)$ and let $\gamma_\phi=\{x\in X:\|x-q\|=R_\phi\}$ be the set of sites on its empty sphere.
Since $q\in V_g$ for every $g\in\gamma_\phi$, this set is a Delaunay simplex.
The combinatorial KKT conditions~\cite[Theorem~4.3(i)]{bauer2017morse} imply that $S(q,R_\phi)$ is the smallest circumsphere of $\gamma_\phi$.
In particular, $q\in\aff\gamma_\phi$, so it has unique barycentric coordinates
\[
    q=\sum_{g\in\gamma_\phi}\beta_g g,
    \qquad
    \sum_{g\in\gamma_\phi}\beta_g=1.
\]
If $\beta_v=0$ for some $v\in\gamma_\phi$, then $q\in\aff(\gamma_\phi\setminus\{v\})$, so $S(q,R_\phi)$ is the smallest circumsphere of this proper face and passes through the omitted site $v$, contradicting assumption~\ref{ass:circumsphere}.
Therefore every $\beta_g$ is nonzero.
Define the \emph{Front} and \emph{Back} faces by
\[
    E_\phi=\{g\in\gamma_\phi:\beta_g>0\},
    \qquad
    B_\phi=\{g\in\gamma_\phi:\beta_g<0\}
          =\gamma_\phi\setminus E_\phi.
\]
The Front face is nonempty since the coefficients sum to one.
Bauer~\cite[Section~4.3]{bauer2017morse} shows that $\gamma_\phi$, $E_\phi$, and $B_\phi$ are respectively the On, Front, and Back sets of $S(q,R_\phi)$.

For simplices $E\subseteq\gamma$, write $[E,\gamma]=\{\sigma:E\subseteq\sigma\subseteq\gamma\}.$
The Delaunay Morse Function Corollary~\cite[Corollary~4.6]{bauer2017morse} identifies the simplices sharing a smallest empty circumsphere as such an interval, with Front as its bottom and On as its top.
These intervals form the generalized discrete gradient of $s_X$, hence a partition of the nonempty Delaunay simplices~\cite[Section~2.2]{bauer2017morse}.
Since an Alpha center $q$ determines its radius $\dd(q,X)$, sharing this sphere is equivalent to sharing the center.
We therefore obtain the following description.

\begin{theorem}[Delaunay fibers; \cite{bauer2017morse}] 
\label{thm:fibers}
The fibers of the Alpha center map $q$ are the intervals $\phi=[E_\phi,\gamma_\phi].$
They partition the simplices of $\Del(X)$.
\end{theorem}
We call $E_\phi$ the \emph{bottom} and $\gamma_\phi$ the \emph{top} of the fiber, with codimension $\operatorname{codim}\phi =\dim\gamma_\phi-\dim E_\phi=|B_\phi|.$
We write $\phi=[E,\gamma]$ and note that every simplex in $\phi$ has Alpha value $R_\phi$.

\begin{definition}[Critical simplices]\label{def:centered}
A Delaunay simplex is \emph{critical} if its fiber consists only of that simplex.
Geometrically, $\sigma$ is critical if and only if $q(\sigma)\in|\sigma|.$
\end{definition}

Every vertex is critical because its Alpha center is itself.
By Lemma~\ref{lem:geometric-inclusions}, a simplex is critical exactly when its Alpha and full Flood values agree.
The bottom of a non-singleton fiber therefore cannot be a vertex, and hence $\dim E\ge1$, and $1\le\operatorname{codim}\phi\le d-1.$
In particular, every non-singleton planar fiber has codimension one.

\begin{lemma}\label{lem:order}
If $\tau\subseteq\sigma\in\Del(X)$, then $\fA(\tau)\le\fA(\sigma)$, with equality if and only if $\tau$ and $\sigma$ belong to the same fiber.
\end{lemma}

\begin{proof}
Fix $x_0\in\tau$.
The inclusion $\dual{\sigma}\subseteq\dual{\tau}$ gives
\[
    \fA(\tau)^2
    =\min_{z\in\dual{\tau}}\|z-x_0\|^2
    \le\min_{z\in\dual{\sigma}}\|z-x_0\|^2
    =\fA(\sigma)^2.
\]
If equality holds, then $q(\sigma)$ also minimizes $\|z-x_0\|^2$ on $\dual{\tau}$.
Uniqueness of this minimizer gives $q(\sigma)=q(\tau)$, so the simplices belong to the same fiber.
Conversely, simplices in the same fiber have the same Alpha radius.
\end{proof}

\subsection{Faces that determine the Flood value}
\label{sec:center-directed}
\label{sec:distance-growth}

For a non-singleton fiber, the center lies outside its top simplex.
We show that a point maximizing the distance to $X$ must belong to a facet containing the bottom simplex.
The planar triangle--edge case appears in \cite[proof of Lemma~11]{graf2025flood}.
The following proposition extends this maximizer property to non-singleton Delaunay fibers in arbitrary dimension.

\begin{proposition}
\label{cor:facets}
For every non-singleton fiber $\phi=[E,\gamma]$,
\[
    \fF(\gamma)
    =\max_{v\in B_\phi}\fF(\gamma\setminus\{v\}).
\]
Moreover, every maximizer of $\dd(\cdot,X)$ on $|\gamma|$ belongs to at least one of these facets.
\end{proposition}

\begin{proof}
Write $q=q(\gamma)$ for the fiber center and $R=\fA(\gamma)=\dd(q,X)$.
Since $q\in\dual{\gamma}$, every vertex of $\gamma$ is at distance $R$ from $q$, and the open ball of radius $R$ centered at $q$ contains no site of $X$.
Consequently, $\|q-g\|=R\quad(g\in\gamma),$ and $\|q-x\|\ge R\quad(x\in X).$

The maximum exists by continuity on the compact simplex.
Let $p\in|\gamma|$ be any maximizer.
Write $p=\sum_{g\in\gamma}\alpha_g g,$ and $    q=\sum_{g\in\gamma}\beta_g g,$ where $\alpha_g\ge0$, both sets of coefficients sum to one, and $\beta_g>0$ on $E$ while $\beta_g<0$ on $B_\phi$.
We will show that $\alpha_v=0$ for some $v\in B_\phi$.

Suppose, by contradiction, that $\alpha_v>0$ for all $v\in B_\phi$.
For $0<s<1$, define
\[
    p_s=(1-s)p+sq
       =\sum_{g\in\gamma}
          \bigl((1-s)\alpha_g+s\beta_g\bigr)g.
\]
For $g\in E$, the coordinate is nonnegative since $\alpha_g\ge0$, $\beta_g>0$.
For $g\in B_\phi$, the coordinate is
\[
    (1-s)\alpha_v+s\beta_v
    =\alpha_v-s(\alpha_v-\beta_v).
\]
Since $B_\phi$ is finite and nonempty, $\alpha_v >0$ by assumption and $\beta_v<0$, then $0<\frac{\alpha_v}{\alpha_v - \beta_v} < 1$ and we can choose $s$ such that  $0<s< \min_{v\in B_\phi} \frac{\alpha_v}{\alpha_v-\beta_v}<1.$
For this choice, all coordinates of $p_s$ are nonnegative and satisfy
\[
    \sum_{g\in\gamma}
    \bigl((1-s)\alpha_g+s\beta_g\bigr)
    =(1-s)\sum_{g\in\gamma}\alpha_g
      +s\sum_{g\in\gamma}\beta_g
    =1,
\]
so $p_s\in|\gamma|$.
Let $L=\|q-p\|$, $q$ has a negative barycentric coordinate, so $q\notin|\gamma|$, and since $p\in|\gamma|$, we have $L>0$.
The estimate in \eqref{eq:pointwise-alpha-flood} gives $\dd(p,X)^2\le R^2-\|p-q\|^2=R^2-L^2$, and hence $R^2\ge\dd(p,X)^2+L^2.$
We will show that $p$ cannot be the maximizer for $d(\cdot, X)$.
Fix $x\in X$.
Since $p_s-x=(1-s)(p-x)+s(q-x),$ expanding the squared norm gives
\[
\begin{aligned}
    \|p_s-x\|^2
    &=(1-s)^2\|p-x\|^2+s^2\|q-x\|^2+2s(1-s)\langle p-x,q-x\rangle.
\end{aligned}
\]
Notice that, $L^2
    =\|(p-x)-(q-x)\|^2=\|p-x\|^2+\|q-x\|^2
      -2\langle p-x,q-x\rangle.$
Thus  $2\langle p-x,q-x\rangle
    =\|p-x\|^2+\|q-x\|^2-L^2.$
Substituting and collecting terms gives
\[
\begin{aligned}
    \|p_s-x\|^2
    &=\bigl((1-s)^2+s(1-s)\bigr)\|p-x\|^2 + \bigl(s^2+s(1-s)\bigr)\|q-x\|^2
      -s(1-s)L^2\\
    &=(1-s)\|p-x\|^2+s\|q-x\|^2-s(1-s)L^2\\
    &\ge (1-s)\dd(p,X)^2+sR^2-s(1-s)L^2
\end{aligned}
\]
since $\|p-x\|\ge\dd(p,X)$,  $\|q-x\|\ge R$, and $0<s<1$.
Using $R^2\ge\dd(p,X)^2+L^2$, we get
\[
\begin{aligned}
    \|p_s-x\|^2
    &\ge (1-s)\dd(p,X)^2
        +s\bigl(\dd(p,X)^2+L^2\bigr)
        -s(1-s)L^2\\
    &=\bigl((1-s)+s\bigr)\dd(p,X)^2
        +\bigl(s-s(1-s)\bigr)L^2=\dd(p,X)^2+s^2L^2.
\end{aligned}
\]
The same bound holds for every $x\in X$, so taking the minimum gives
\[
\begin{aligned}
    \dd(p_s,X)^2
    &=\min_{x\in X}\|p_s-x\|^2\ge\dd(p,X)^2+s^2L^2>\dd(p,X)^2,
\end{aligned}
\]
where the last inequality uses $s>0$ and $L>0$.
$p_s\in|\gamma|$, so this contradicts the maximality of $p$.
Thus $\alpha_v=0$ for some $v\in B_\phi$, so $p\in|\gamma\setminus\{v\}|$.
Since $v\notin E$, this facet contains $E$, and
\[
    \fF(\gamma)
    =\dd(p,X)
    \le\fF(\gamma\setminus\{v\})
    \le\fF(\gamma).
\]
The inequality follows because
$|\gamma\setminus\{v\}|\subseteq|\gamma|$.
Thus this facet has the same Flood value as $\gamma$.
All other facets have Flood value at most $\fF(\gamma)$ so $\fF(\gamma)
    =\max_{v\in B_\phi}\fF(\gamma\setminus\{v\}).$
\end{proof}

\begin{figure}[t]
    \centering
    \includegraphics[width=0.7\linewidth]
        {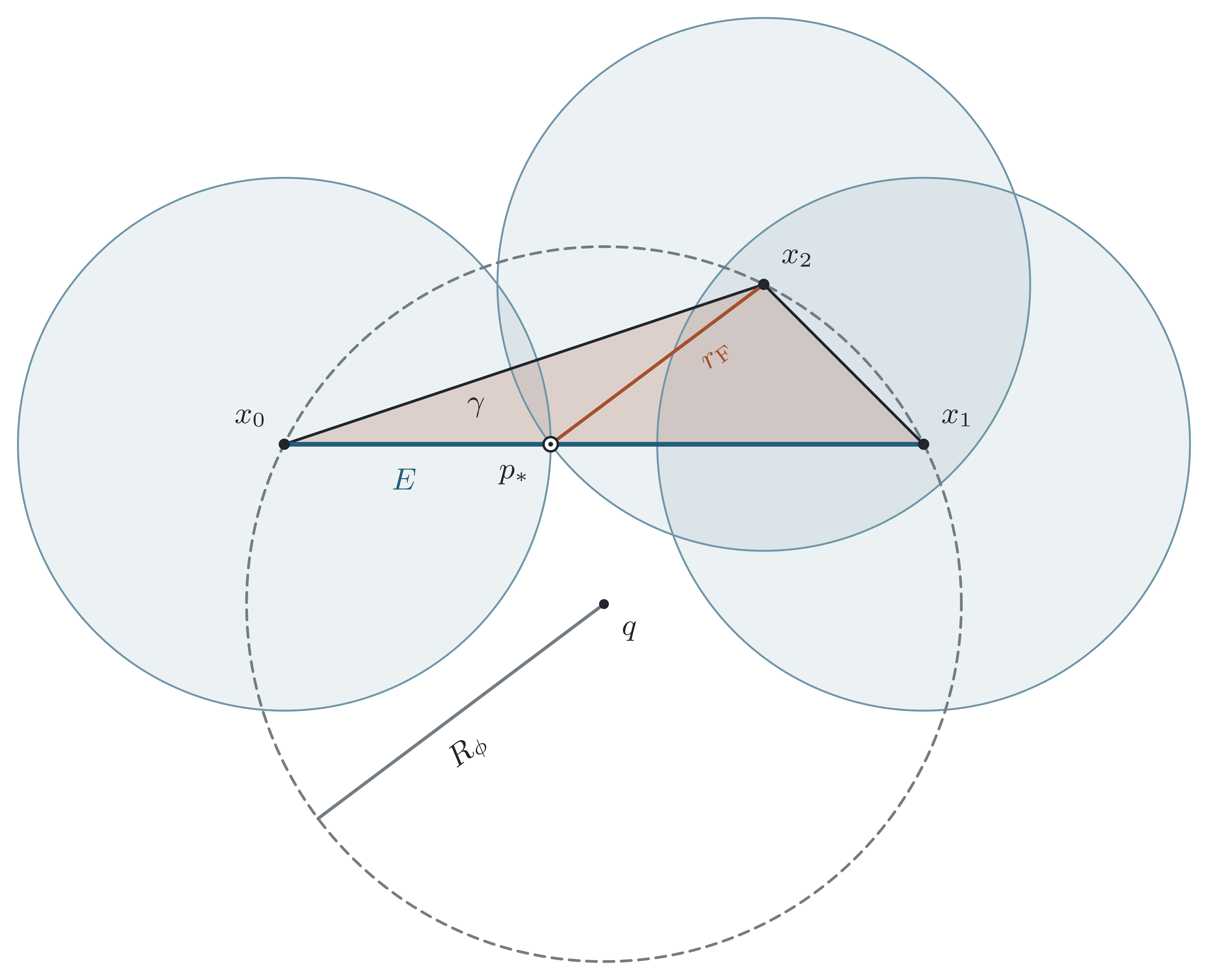}
    \caption{
    A planar codimension-one fiber $\phi=[E,\gamma]$, where $E$ is the long edge, $\gamma$ is the triangle and both share the Alpha center $q$ and radius $R_\phi$.
    The point $p_*\in|E|$ maximizes $d(\cdot,X)$ on both $|E|$ and $|\gamma|$, so their common Flood value is $r_F=f_{\mathrm{Flood}}(E)=f_{\mathrm{Flood}}(\gamma)<R_\phi$.
    The blue disks are the sensing balls at radius $r_F$, and the dashed circle is the empty circumsphere centered at $q$.
    }
    \label{fig:flood-facet-maximum}
\end{figure}

\begin{corollary}[Codimension-one fibers]
\label{cor:codimone}
For a fiber $\phi=[E,\gamma]$ with $\gamma=E\cup\{v\}$,
\[
    \fF(\gamma)=\fF(E),
    \qquad
    \argmaxop_{p\in|\gamma|}\dd(p,X)
    =\argmaxop_{p\in|E|}\dd(p,X).
\]
\end{corollary}

\begin{proof}
Here $B_\phi=\{v\}$, so the only facet selected by Proposition~\ref{cor:facets} is $E$.
The proposition gives equality of the maximum values and places every maximizer on $E$.
Conversely, a maximizer on $E$ attains the same value on $\gamma$.
Figure~\ref{fig:flood-facet-maximum} illustrates this equality.
\end{proof}

\subsection{Degrees of additional persistence}
\label{sec:additional-degrees}
\label{sec:toggle-collapses}

For $d\ge2$, the facet equality allows us to collapse Flood onto a subcomplex containing Alpha, with additional simplices of dimension at most $d-2$.
Using the collapse theorems recalled in Appendix~\ref{app:morse-background}, we obtain isomorphisms with Alpha persistence in degrees $d-1$ and higher.

\begin{theorem}\label{cor:top-degree-exactness}
Let $d\ge2$.
For every $r\ge0$, there is a subcomplex $K_r$ such that
\[
\Al_r(X)\subseteq K_r\subseteq\Fl_r(X),
\qquad
\Fl_r(X)\searrow K_r,
\]
and every simplex $\sigma\in K_r\setminus\Al_r(X)$ satisfies $\dim\sigma\le d-2$.
Thus, for every $i\ge d-1$, the inclusions $A_r\hookrightarrow F_r$ induce a natural isomorphism of persistence modules and together with Theorem~\ref{thm:splitting}, we have 
\[
H_i(F_\bullet)\cong
\begin{cases}
H_0(A_\bullet), & i=0,\\
H_i(A_\bullet)\oplus H_i(F_\bullet,A_\bullet), & 1\le i\le d-2,\\
H_i(A_\bullet), & i\ge d-1.
\end{cases}
\]
\end{theorem}
\begin{proof}
Fix $r\ge0$ and write $A=\Al_r(X)$ and $F=\Fl_r(X)$, so that $A\subseteq F$.
The Gradient Collapsing Theorem~\cite[Theorem~2.1]{bauer2017morse} says that if $F$ carries a discrete gradient and $K\subseteq F$ is a subcomplex, then $F\searrow K$ whenever $F\setminus K$ is a union of pairs of that gradient.
We will construct a discrete gradient on $F$ by pairing simplices within each Delaunay fiber.
To obtain $K_r$, we will omit every simplex of $F\setminus A$ of dimension at least $d-1$ together with a partner chosen via vertex refinements.
We must therefore show that each such simplex has a partner in $F\setminus A$ and that $K_r$ is a subcomplex.

For each non-singleton fiber $\phi=[E_\phi,\gamma_\phi]$, Proposition~\ref{cor:facets} gives a vertex $v_\phi\in\gamma_\phi\setminus E_\phi$ such that $\fF(\gamma_\phi\setminus\{v_\phi\})=\fF(\gamma_\phi).$
The fibers form the generalized discrete gradient of the Alpha radius function~\cite[Corollary~4.6]{bauer2017morse}.
Bauer and Edelsbrunner's vertex refinement allows an arbitrary choice of one vertex in $\gamma_\phi\setminus E_\phi$ for each non-singleton interval~\cite[Section~2.2]{bauer2017morse}.
In each fiber we use the vertex $v_\phi$ chosen above, so the refinement pairs
\begin{equation}\label{eq:toggle-pairs}
    (\tau,\tau\cup\{v_\phi\}),
    \qquad
    E_\phi\subseteq\tau\subseteq\gamma_\phi\setminus\{v_\phi\}.
\end{equation}
Figure~\ref{fig:vertex-refinement-collapse} illustrates this refinement.
Taken over all non-singleton fibers, the pairs in~\eqref{eq:toggle-pairs} form a discrete gradient $\mathcal M$ on $\Del(X)$, with the lower simplex first in each pair.
By the restriction property in Appendix~\ref{app:ordinary-gradients}, the induced discrete gradient on the subcomplex $F\subseteq\Del(X)$ is
\[
    \mathcal M_r=\bigl\{(\tau,\eta)\in\mathcal M:\tau\in F,\ \eta\in F\bigr\}.
\]

Consider a simplex $\sigma\in F\setminus A$ of dimension at least $d-1$.
At radius $r$ it has entered Flood but has yet to enter Alpha, so $\fF(\sigma)\le r<\fA(\sigma)$.
If $\sigma$ belonged to a singleton fiber of the Alpha center map $q$, then $q(\sigma)\in|\sigma|$ by Definition~\ref{def:centered}, and hence
\[
    \fF(\sigma)=\max_{p\in|\sigma|}\dd(p,X)
    \ge \dd(q(\sigma),X)=\fA(\sigma).
\]
This contradicts $\fF(\sigma)<\fA(\sigma)$, so $\sigma$ belongs to a non-singleton fiber $\phi=[E_\phi,\gamma_\phi]$.

Let $\sigma'$ be the partner assigned to $\sigma$ by the vertex refinement~\eqref{eq:toggle-pairs} on $\Del(X)$.
Both simplices lie in the same fiber $\phi$ and share its Alpha radius, so $\fA(\sigma')=\fA(\sigma)>r$ and $\sigma'$ lies outside $A$.
To show that $\mathcal M_r$ pairs $\sigma$ with $\sigma'$, it remains to prove that $\sigma'\in F$, since $\sigma\in F$ by assumption.
If $v_\phi\in\sigma$, its partner $\sigma'=\sigma\setminus\{v_\phi\}$ still contains $E_\phi$, since $v_\phi\notin E_\phi$.
This face of $\sigma$ belongs to $F$ because $F$ is a subcomplex of $\Del(X)$.
If $v_\phi\notin\sigma$, the containment $\sigma\subseteq\gamma_\phi$ gives $\sigma\subseteq\gamma_\phi\setminus\{v_\phi\}$.
Since $\dim\sigma\ge d-1$ by hypothesis and every Delaunay simplex has dimension at most $d$, we have
\[
    d-1\le\dim\sigma\le\dim(\gamma_\phi\setminus\{v_\phi\})
    =\dim\gamma_\phi-1\le d-1.
\]
Thus $\sigma$ is a face of $\gamma_\phi\setminus\{v_\phi\}$ of the same dimension, so it equals this facet.
Its partner is therefore $\sigma'=\gamma_\phi$.
The choice of $v_\phi$ in Proposition~\ref{cor:facets} now gives $\fF(\sigma')=\fF(\sigma)\le r$, so $\sigma'\in F$ in this case as well.
We thus have $\{\sigma,\sigma'\}\subseteq F\setminus A$.

Define the collection of pairs to be removed and the target complex $K_r$ by
\[
    \mathcal P_r
      =\bigl\{(\tau,\eta)\in\mathcal M_r :
         \{\tau,\eta\}\subseteq F\setminus A,\ \dim\eta\ge d-1\bigr\},
    \qquad
    K_r=F\setminus\bigcup_{(\tau,\eta)\in\mathcal P_r}\{\tau,\eta\}.
\]
Since $A\subseteq F$ and both members of every removed pair lie in $F\setminus A$, we have $A\subseteq K_r$.

For each $(\tau,\eta)\in\mathcal P_r$, the lower simplex $\tau$ is a facet of $\eta$, so $\dim\tau=\dim\eta-1\ge d-2$.
By construction, $K_r$ therefore retains every simplex of $F$ of dimension at most $d-3$.
Now take $\xi\in K_r$.
If $\xi\in A$, every face of $\xi$ belongs to $A\subseteq K_r$.
Suppose instead that $\xi\in K_r\setminus A$.
If $\dim\xi\ge d-1$, the preceding argument places $\xi$ in a pair of $\mathcal M_r$ with both members in $F\setminus A$.
The upper simplex of that pair has dimension at least $\dim\xi\ge d-1$, so the pair belongs to $\mathcal P_r$ and was removed when we formed $K_r$.
This contradicts $\xi\in K_r$. Hence $\dim\xi\le d-2$, and each proper face of $\xi$ belongs to $K_r$ because it has dimension at most $d-3$.
This proves that $K_r$ is a subcomplex, and its complement is $F\setminus K_r=\bigcup_{(\tau,\eta)\in\mathcal P_r}\{\tau,\eta\}.$
Since $\mathcal P_r\subseteq\mathcal M_r$, each pair in this union belongs to the discrete gradient on $F$.
Thus every simplex of $F\setminus K_r$ is paired by that gradient with another simplex of $F\setminus K_r$, as required by the Gradient Collapsing Theorem. 
We conclude that $F\searrow K_r$.

Each elementary collapse in $F\searrow K_r$ induces a deformation retraction fixing $|K_r|$ pointwise, and hence also fixing $A_r=|A|$.
Their composition gives a homotopy equivalence of pairs $(F_r,A_r)\simeq(|K_r|,A_r)$.
Choose an orientation for each simplex of $K_r$. Its oriented $j$-simplices form a basis of $C_j(K_r)$, and those belonging to $A$ span $C_j(A)$.
In the quotient $C_j(K_r,A)=C_j(K_r)/C_j(A)$, the images of the remaining basis elements therefore form a basis indexed by the $j$-simplices of $K_r\setminus A$.
All these simplices have dimension at most $d-2$, so $C_j(K_r,A)=0$ for $j\ge d-1$.
By the identification of simplicial and singular homology for simplicial pairs, it follows that $H_j(F_r,A_r)\cong H_j(|K_r|,A_r)=0$ for $j\ge d-1$.

For $i\ge d-1$ the long exact sequence of $(F_r,A_r)$ thus contains the exact segment
\[
    0=H_{i+1}(F_r,A_r)\longrightarrow H_i(A_r)
    \xrightarrow{(\iota_r)_*} H_i(F_r)\longrightarrow H_i(F_r,A_r)=0,
\]
where $\iota_r:A_r\hookrightarrow F_r$ is the inclusion.
Exactness makes $(\iota_r)_*$ both injective and surjective.
The role of $K_r$ was to prove that this inclusion induces an isomorphism at the fixed radius $r$.
For $r\le s$, the composites $A_r\hookrightarrow A_s\hookrightarrow F_s$ and $A_r\hookrightarrow F_r\hookrightarrow F_s$ are the same inclusion.
Applying $H_i$ therefore gives $(\iota_s)_*\circ\alpha_{r,s}=\varphi_{r,s}\circ(\iota_r)_*,$ where $\alpha_{r,s}$ and $\varphi_{r,s}$ are the Alpha and Flood persistence maps.
Thus the inclusion-induced isomorphisms assemble into the asserted isomorphism of persistence modules.
\end{proof}

This proof recovers the planar collapse proved in~\cite[Appendix~C.2.3]{graf2025flood}.
When $d=2$, the only possible simplices in $K_r\setminus A$ would be vertices, but Alpha and Flood have the same vertex set.
Thus $K_r=A$ and $\Fl_r(X)\searrow\Al_r(X)$ for every $r\ge0$.

% In dimension three, additional persistence intervals can occur only in degree one, as illustrated by the counterexample in Section~\ref{sec:cex}.
% Section~\ref{sec:geometric_bounds} uses the same fiber geometry to control the radii at which additional intervals can occur and to bound their lifetimes.

\SocgLineCheckpoint{geometry}

\section{Bounds on Additional Persistence}
\label{sec:geometric_bounds}
Throughout this section, assume $d\ge2$.
We use the Flood values on each Delaunay fiber to locate the radii at which additional intervals can occur.

\subsection{Fiber windows and localization}
\label{sec:fiber-localization}

Let $\mathcal N$ be the set of non-singleton fibers.
The window of $\phi=[E_\phi,\gamma_\phi]\in\mathcal N$ is
$I_\phi=[\fF(E_\phi),\fF(\gamma_\phi))$.
By monotonicity, every simplex of $\phi$ has Flood value between these endpoints.
Suppose there is a vertex $v_\phi\in B_\phi$ such that
\begin{equation}\label{eq:flood-equal-value-toggle}
    \fF(\sigma)=\fF(\sigma\cup\{v_\phi\})
    \qquad\text{for every }E_\phi\subseteq\sigma
    \subseteq\gamma_\phi\setminus\{v_\phi\}.
\end{equation}
Then the two members of each pair in~\eqref{eq:toggle-pairs} enter Flood together and also enter Alpha together since they lie in the same fiber.
At every radius each pair therefore lies entirely inside or entirely outside Flood, and likewise for Alpha, so the pairs collapse away the part of the fiber that is in Flood but not in Alpha.
By Proposition~\ref{prop:fiber-windows}, such a fiber contributes no relative homology and only the remaining fibers can create additional intervals.
Let $\mathcal N_*$ consist of the fibers in $\mathcal N$ for which no such vertex exists, and set $W_*=\bigcup_{\phi\in\mathcal N_*}I_\phi$.

\begin{proposition}\label{prop:fiber-windows}
For every $r\ge0$ outside $W_*$, we have $\Fl_r(X)\searrow\Al_r(X)$.
\end{proposition}

\begin{proof}
Fix $r\notin W_*$ with $r\ge0$, and let $F=\Fl_r(X)$ and $A=\Al_r(X)$.
By Lemma~\ref{lem:geometric-inclusions}, $A$ is a subcomplex of $F$.
To use the Gradient Collapsing Theorem~\cite[Theorem~2.1]{bauer2017morse}, we will construct a discrete gradient on $F$ in which $F\setminus A$ is a union of pairs.

Use the vertex refinement~\eqref{eq:toggle-pairs} on $\Del(X)$, choosing $v_\phi$ to satisfy~\eqref{eq:flood-equal-value-toggle} whenever possible and take any $v_\phi\in B_\phi$ otherwise.
Restrict this gradient to the pairs whose two members lie in $F$, as in Theorem~\ref{cor:top-degree-exactness}.
Take $\sigma\in F\setminus A$.
Its Flood value is strictly smaller than its Alpha value, so its fiber $\phi$ is non-singleton by Lemma~\ref{lem:geometric-inclusions} and Definition~\ref{def:centered}.
If $\phi\notin\mathcal N_*$, its partner has the same Flood value as $\sigma$.
If $\phi\in\mathcal N_*$, then $r\notin I_\phi$ and $\sigma\in F$ imply $r\ge\fF(\gamma_\phi)$, so the whole fiber belongs to $F$.
In either case the partner lies in $F$ and has the same Alpha value as $\sigma$, which exceeds $r$.
Thus the restricted gradient pairs every simplex of $F\setminus A$ with another simplex of $F\setminus A$, giving the collapse.
\end{proof}

This proposition tells us that an additional bar can persist only through a stretch of overlapping or touching windows in which some fiber of $\mathcal N_*$ is partly present in Flood, with its bottom simplex already present and the top simplex still absent.
Write $\Lambda(X)$ for the length of the longest connected component of $W_*$, with $\Lambda(X)=0$ when $W_*=\varnothing$.

\begin{remark}[Computing $\Lambda(X)$]
Given the Alpha and full Flood values on $\Del(X)$, finding $\Lambda(X)$ requires no persistence computation.
The fibers are determined by the Alpha values (Lemma~\ref{lem:order}), and condition~\eqref{eq:flood-equal-value-toggle} only compares Flood values within a fiber.
The windows of $\mathcal N_*$ are intervals in $\mathbb R$, so the components of $W_*$ are found by sorting them by the left endpoints and merging overlapping ones in a single pass, in $O(m\log m)$ time for fixed $d$, where $m$ is the number of simplices of $\Del(X)$.
\end{remark}

\subsection{Bottleneck bound}
\label{sec:interleavings}\label{sec:additional-lifetimes}

Write $F_\bullet(X,L)=\Fl_\bullet(X,L)$ and $A_\bullet(X)=\Al_\bullet(X)$.
The bottleneck distance $d_B$ is the infimum of the costs of partial matchings of the two diagrams, counted with multiplicity~\cite[Section~4.2]{chazal2013structurestabilitypersistencemodules}.
The cost of a matching is the supremum of its pointwise costs, taken to be zero for empty diagrams.
Matched finite points contribute their $\ell^\infty$ distance, and an unmatched finite point $(b,e)$ contributes its distance $(e-b)/2$ to the diagonal.

Take $\rho$ defined in Remark~\ref{rem:delcech}.
By Proposition~\ref{cor:facets}, the Flood value of the top simplex of a fiber equals that of one of its facets, $\fF(\gamma_\phi)=\max_{v\in B_\phi}\fF(\gamma_\phi\setminus\{v\})$.
The enclosing radius bounds the Flood value from above and gives a geometric \emph{size} for the fiber,
$\rho_\phi=\max_{v\in B_\phi}\rho\bigl(\gamma_\phi\setminus\{v\}\bigr)$.
We set $\rho_*(X)=\max_{\phi\in\mathcal N_*}\rho_\phi$ to be the size of the largest fiber in $\mathcal{N_*}$, with $\rho_*(X)=0$ if $\mathcal N_*=\varnothing$.

\begin{figure}[t]
    \centering
    \includegraphics[width=0.8\linewidth]{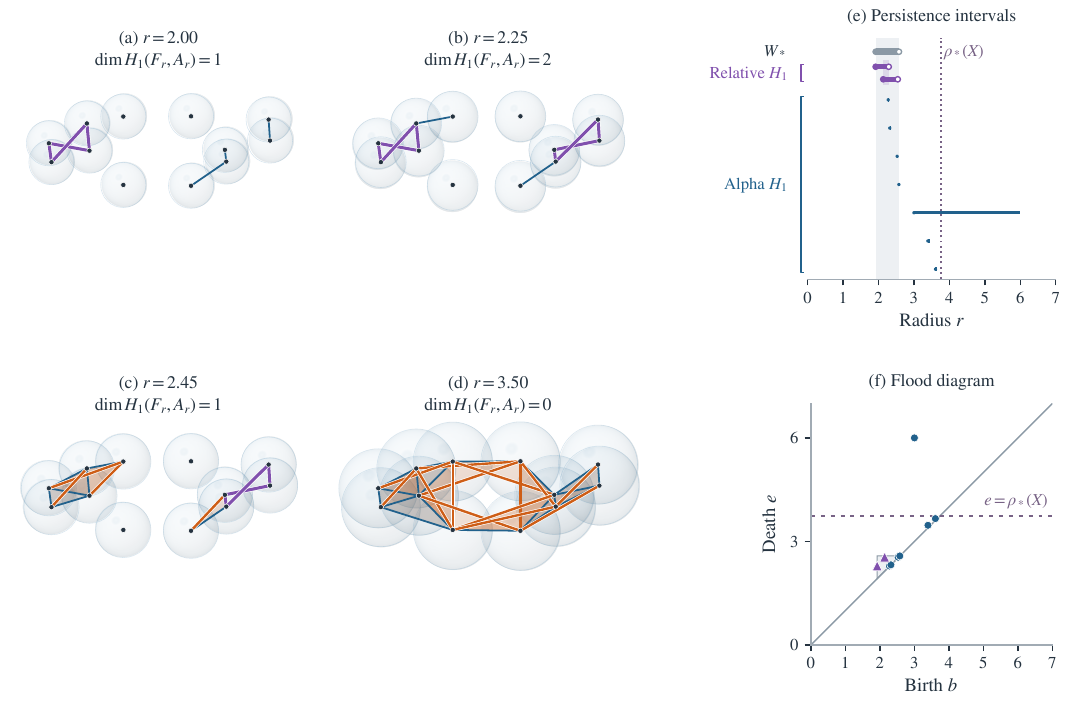}
    \caption{Illustration of full Flood on a point cloud in $\R^3$.
    (a)--(d) Radius-$r$ balls and Flood simplices, with Alpha simplices in blue, additional simplices in orange, and relative cycles in violet.
    (e)--(f) Flood's degree-one barcode and persistence diagram with elements from the Alpha complex in blue and the relative summand in violet. 
    The shaded region in (e) is $W_*$ and every point above death time $\rho_*(X)$ in (f) must correspond to an Alpha cycle.
    }
    \label{fig:refined-window-persistence}
\end{figure}
\begin{theorem}[Window bound]\label{cor:full-flood-bottleneck}
Let $X\subset\R^d$ be finite and in general position, with $d\ge2$.
\begin{enumerate}[(a)]
    \item\label{part:window-support}
    Each additional interval $[b,e)$ lies in a single connected component $[s,t)$ of $W_*$, and $e\le\rho_*(X)$.
    \item\label{part:window-distance}
    For every $i\ge0$,
    \[
        d_B\bigl(\dgm_i F_\bullet(X,X),\dgm_i A_\bullet(X)\bigr)
        \le \frac{\Lambda(X)}{2}\le\frac{\rho_*(X)}{2}.
    \]
    The two barcodes agree, including multiplicities, on intervals longer than $\Lambda(X)$.
\end{enumerate}
\end{theorem}

\begin{proof}
By Proposition~\ref{prop:fiber-windows}, relative homology vanishes at every radius outside $W_*$.
An additional interval $[b,e)$ must be contained in $W_*$ since an interval summand is nonzero at every radius in $[b,e)$. 
$[b,e)$ is connected, thus it lies in a single component $[s,t)$.
Hence $s\le b<e\le t$ and $e-b\le t-s\le\Lambda(X)$.

To bound $t$, recall from Remark~\ref{rem:delcech} that
$f_{\mathrm{Flood}}(\tau) \le \rho(\tau)$ for every $\tau \in \mathrm{Del}(X)$.
For every $\phi \in N_*$, Proposition~\ref{cor:facets} gives
\[
    \fF(\gamma_\phi)
    =\max_{v\in B_\phi}\fF(\gamma_\phi\setminus\{v\})
    \le\max_{v\in B_\phi}\rho(\gamma_\phi\setminus\{v\})
    \le\rho_*(X).
\]
Consequently $W_*\subseteq[0,\max_{\phi\in\mathcal N_*}\fF(\gamma_\phi))\subseteq[0,\rho_*(X))$.
This gives $e\le t\le\rho_*(X)$ for every additional interval and $\Lambda(X)\le\rho_*(X)$.
Figure~\ref{fig:refined-window-persistence} illustrates the geometric bound.

By Theorem~\ref{thm:splitting}, each Alpha point can be matched to its copy in full Flood at no cost.
The remaining points come from the relative summand and cost $(e-b)/2\le\Lambda(X)/2$.
\end{proof}

The first inequality in (b) is sharp in $\mathbb{R}^3$.
In the configuration of Proposition~\ref{prop:four-point-counterexample}, every non-singleton fiber other than $[CD,ABCD]$ has codimension one, so \[W_*\subseteq[\fF(CD),\fF(ABCD)),\]
and one can check that full Flood has an additional degree-one interval equal to this window, while Alpha has no degree-one intervals.
\begin{remark}[Diameter form]\label{rem:window-diameter}
Jung's theorem~\cite{jung_constant} gives $\rho(Y)\le c_j\diam(Y)$ for $j=\dim\aff Y$ and $c_j=\sqrt{j/(2(j+1))}$, the same constants used to compare \v{C}ech and Vietoris--Rips complexes~\cite[Theorem~2.5]{desilva2007coverage}.
Each facet in $\rho_*(X)$ has dimension at most $d-1$, so $\rho_*(X)\le c_{d-1}\diam(X)$ and Theorem~\ref{cor:full-flood-bottleneck} gives $d_B\le\sqrt{(d-1)/(8d)}\,\diam(X)$.
\end{remark}

\subsection{Landmark approximation}
\label{sec:landmark-approximation}
The preceding comparison also yields an approximation bound for landmark Flood.
For nonempty finite sets $X,X'\subset\mathbb{R}^d$, their Hausdorff distance is
\[
d_H(X,X') = \max\left\{
    \max_{p\in X} d(p,X'),
    \max_{q\in X'} d(q,X)
\right\}.
\]
\cite[Theorem~2]{graf2025flood} gives the following stability result for a fixed landmark set $L$:
\[
d_B\!\left(
    \dgm_i\bigl(\operatorname{Flood}_\bullet(X,L)\bigr),
    \dgm_i\bigl(\operatorname{Flood}_\bullet(X',L)\bigr)
\right)
\le d_H(X,X'),
\qquad i\ge 0.
\]
Combining this estimate for $X'=L$ with Theorem~\ref{cor:full-flood-bottleneck} gives the following corollary. 

\begin{corollary}\label{thm:landmark-approximation}
Let $\varnothing\ne L\subseteq X\subset\R^d$, $d\ge2$, be finite sets satisfying the general-position assumptions.
Let $\Lambda(L)$ and $\rho_*(L)$ be the quantities defined above for full Flood on $L$.
For every $i\ge0$,
\[
    d_B\bigl(\dgm_i\,F_\bullet(X,L),\dgm_i\,A_\bullet(X)\bigr)
    \le 2d_H(X,L)+\frac{\Lambda(L)}2
    \le 2d_H(X,L)+\frac{\rho_*(L)}2.
\]
For $i=0$ or $i\ge d-1$, the bound improves to $2d_H(X,L)$.
\end{corollary}

\begin{proof}
Theorem~2 in \cite{graf2025flood}, applied to the sets $X$ and $L$ with the landmark set fixed at $L$, along with their results on the stability of Alpha persistence gives 
\[
\begin{aligned}
    d_B\bigl(\dgm_i\,F_\bullet(X,L),\dgm_i\,F_\bullet(L,L)\bigr)
    &\le d_H(X,L),\quad d_B\bigl(\dgm_i\,A_\bullet(L),\dgm_i\,A_\bullet(X)\bigr)\le d_H(X,L).
\end{aligned}
\]
Our full-Flood comparison, Theorem~\ref{cor:full-flood-bottleneck}, applied to $L$, gives
\[
    d_B\bigl(\dgm_i\,F_\bullet(L,L),\dgm_i\,A_\bullet(L)\bigr)
    \le\frac{\Lambda(L)}2\le\frac{\rho_*(L)}2.
\]
Therefore, by the triangle inequality,
\[
\begin{aligned}
    d_B\bigl(\dgm_i\,F_\bullet(X,L),\dgm_i\,A_\bullet(X)\bigr)
    &\le d_B\bigl(\dgm_i\,F_\bullet(X,L),\dgm_i\,F_\bullet(L,L)\bigr)\\
    &\quad+ d_B\bigl(\dgm_i\,F_\bullet(L,L),\dgm_i\,A_\bullet(L)\bigr)\\
    &\quad+ d_B\bigl(\dgm_i\,A_\bullet(L),\dgm_i\,A_\bullet(X)\bigr)\\
    &\le 2d_H(X,L)+\frac{\Lambda(L)}2
    \le 2d_H(X,L)+\frac{\rho_*(L)}2.
\end{aligned}
\]
For $i=0$ or $i\ge d-1$, Theorems~\ref{thm:splitting} and~\ref{cor:top-degree-exactness} give identical persistence diagrams for full Flood and Alpha on $L$, so the middle term in the triangle inequality vanishes.
\end{proof}

\SocgLineCheckpoint{bounds}

\section{Discussion}
\label{sec:discussion}
% The four-point counterexample shows that full Flood can have a different homotopy type from Alpha.
% Nevertheless, full Flood preserves every Alpha persistence interval with unchanged endpoints and at least the same multiplicity.
% In $\mathbb R^3$, full Flood and Alpha persistence agree in degrees zero and two, while additional intervals can occur only in degree one.
% The two barcodes agree, including multiplicities, on intervals longer than $C_*(X)$.
% The constant $C_*(X)$ gives a bound on the discrepancy between full Flood and Alpha persistence through the geometry of the Delaunay fibers.

% Combining our full-Flood comparison with the fixed-landmark stability theorem of Graf et al.~\cite[Theorem~2]{graf2025flood} extends their planar approximation guarantee~\cite[Corollary~4]{graf2025flood} to landmark sets $L\subseteq X$ in every ambient dimension $d\ge2$.
% In the plane we recover their bound of $2d_H(X,L)$ in every degree.

The Flood complex offers significant computational advantages for very large point clouds in moderate ambient dimension.
Prior work on mathematical guarantees that would underpin Flood complex computations based these guarantees on the conjecture that the full Flood complex is homotopy equivalent to the Alpha complex.
We show that while this conjecture does not hold beyond the planar case, full Flood persistence captures Alpha persistence with a controllable discrepancy.
This control, in turn, implies control on the bottleneck distance between the landmark Flood complex and the Alpha complex.
Therefore, our work extends the approximation guarantee for landmark Flood to point clouds in arbitrary ambient dimension, including three-dimensional applications, at the cost of a new additive term.
\SocgLineCheckpoint{discussion}

\bibliographystyle{plainurl}
\bibliography{references}

\SocgLineCheckpoint{before-ai}
\section*{AI Statement}
AI tools were used to assist with manuscript organization, editing, and review of the arguments.
The mathematical results and proofs were derived by the human authors.

\SocgLineCheckpoint{after-ai}

\appendix

\section{Verification of the Counterexample}
\label{app:A}
\begin{proof}
The squared edge lengths between the four vertices are
\[
  AB^2 = 16, \qquad AC^2 = BD^2 = 18, \qquad AD^2 = BC^2 = 42, \qquad CD^2 = 100,
\]
where $UV^2$ denotes $\|U-V\|^2$. The four points are affinely independent since $\det(B-A, C-A, D-A) = 32$.
Their circumsphere is empty because there are no other sites, so the Delaunay complex is the tetrahedron with all its faces.
We will use the half-turn isometry $S(x,y,z) = (4-x,\,-y,\,z)$ which exchanges $A$ with $B$ and $C$ with $D$ to simplify some calculations. 

We will first show that the \v{C}ech complex is contractible. Two balls of radius $r=5/2$ intersect when the squared distance between their centers is at most $25$. 
Only $CA$, $AB$, and $BD$ satisfy this and there is no triangular cycle formed, so we do not need to check for higher simplices. 
The \v{C}ech complex at this radius is therefore the path $C-A-B-D$, which is contractible.

We can now show that full Flood contains these edges plus the closing edge which forms a cycle. 
The three edges in the \v{C}ech complex are in the full Flood complex since each has length at most $2r$, so they lie within $X_r$. 
For $CD$, the balls at the endpoints are disjoint, but the balls at $A$ and $B$ cover the middle of the segment (Figure~\ref{fig:flood-counterexample-section}(c)). 
To show this, notice that the ball at $C$ covers the first quarter of the length-$10$ segment, up to $M = (1/2, 2, 1)$, since $\|M-C\|^2 = 25/4 = r^2$. 
The midpoint of $CD$ is $N = (2,0,1)$, and $M$ and $N$ lie in the ball at $A$, since $\|M-A\|^2 = 21/4$ and $\|N-A\|^2 = 5$ are both less than $r^2 = 25/4$. 
Convexity gives $[M,N] \subseteq B_r(A)$ and the half-turn $S$ gives the rest of the route from $N$ to $D$, through the balls at $B$ and $D$.
Thus $[C,D] \subseteq X_r$, and $CD$ belongs to Flood, creating a cycle.

Next, we verify that Flood has no higher-dimensional simplices that would make it contractible at this radius. 
The midpoint $P = (5/2, -2, 1/2)$ of $AD$ is outside every ball since the squared distances to $A, B, C, D$ are $21/2, 13/2, 97/2, 21/2$, all greater than $25/4$. 
Hence $AD$ is absent from Flood, and the half-turn excludes $BC$. 
Every triangular face contains $AD$ or $BC$, so no higher simplices can exist. 
Therefore, Flood is exactly the cycle $C-A-B-D-C$, whose realization is homeomorphic to $S^1$.

To verify that the point cloud is in general position, recall that the first condition, affine independence, was checked above. 
For the second general-position assumption, recall that for an edge $UV$, a third site $W$ lies on the circumsphere where $UV$ spans the diameter only when $\angle UWV$ is a right angle. 
No two of the squared edge lengths $16, 18, 42, 100$ sum to a third, so none of the four triangles has a right angle. 
For a triangular face, its smallest circumsphere could pass through the fourth vertex only if the tetrahedral circumcenter lay in that face plane. 
Since $S$ is an isometry permuting the four points and the circumsphere is unique, the half-turn fixes the circumcenter, placing it on the vertical line through the midpoints $O = (2,0,0)$ of $AB$ and $N = (2,0,1)$ of $CD$. 
Write the circumcenter as $q = (2,0,z)$. 
Since $A$ and $C$ lie on the circumsphere centered at $q$, both must be at the same distance from $q$. 
Equating $\|q-A\|^2 = 2^2 + z^2 = 4 + z^2$ and
$\|q-C\|^2 = 3^2 + (-4)^2 + (z-1)^2 = 25 + (z-1)^2$ gives $4 + z^2 = 26 - 2z + z^2$, so $z = 11$. 
The triangular faces $ABC$ and $ABD$ contain the edge $AB$, so their
planes contain its midpoint $O$. The segment $CD$ meets the plane of $ABC$ only at
$C$, while $D$ lies outside it since the four vertices are affinely independent.
Hence the midpoint $N$ of $CD$ lies outside the plane of $ABC$. Thus the line $ON$
meets the plane of $ABC$ only at $O$. The same argument shows that $ON$ meets the
plane of $ABD$ only at $O$. Exchanging the roles of $AB$ and $CD$, the line $ON$
meets the planes of $ACD$ and $BCD$ only at $N$. Since $q$ lies on $ON$ and is
distinct from both $O$ and $N$, it lies in none of the four face planes.
Singletons have radius zero and the tetrahedron has no omitted site, so the second general-position assumption holds.
\end{proof}

\section{Discrete gradients and collapse theorems}
\label{app:morse-background}
We recall the definitions and collapse theorems of Bauer--Edelsbrunner~\cite[Sections~2.1--2.2]{bauer2017morse} used in Theorem~\ref{cor:top-degree-exactness} and Proposition~\ref{prop:fiber-windows}.

\subsection{Elementary collapses and discrete gradients}
\label{app:ordinary-gradients}

A simplex $\tau$ is a \emph{facet} of $\sigma$ if $\tau\subset\sigma$ and $\dim\sigma=\dim\tau+1$.
The pair $(\tau,\sigma)$ is \emph{free} in a complex $K$ if $\sigma$ is the only simplex of $K$ properly containing $\tau$.
Deleting these two simplices is an \emph{elementary collapse}.
The remaining simplices form a subcomplex, and its realization is a deformation retract of $|K|$.
We write $K\searrow L$ when a finite sequence of elementary collapses ends at $L$.

A \emph{matching} is a collection of facet--cofacet pairs in which each simplex occurs at most once.
Simplices occurring in no pair are called \emph{unpaired}.
Different pairs may share vertices; the requirement is that they share no simplex as a member.

We use Bauer--Edelsbrunner's convention for a \emph{discrete gradient}.
A matching $\mathcal M$ on $K$ is a discrete gradient if there exists a function $g:K\to\mathbb R$ such that, for every proper face relation $\tau\subsetneq\sigma$,
\[
    g(\tau)\le g(\sigma),
    \qquad
    g(\tau)=g(\sigma)
    \quad\Longleftrightarrow\quad
    (\tau,\sigma)\in\mathcal M.
\]
Thus, $g$ increases strictly across every proper face relation except on a matched pair.
The auxiliary function $g$ does not need to be the Flood filtration function.
In particular, the two members of a matched pair do not need to have equal Flood values.

\begin{theorem}[Gradient Collapsing Theorem]
\label{thm:app-gradient-collapse}
Let $\mathcal M$ be a discrete gradient on a finite simplicial complex $K$, and let $L\subseteq K$ be a subcomplex.
If every simplex of $K\setminus L$ is paired with another simplex of $K\setminus L$, then $K\searrow L$.
\end{theorem}

This is Bauer--Edelsbrunner's Theorem~2.1~\cite{bauer2017morse}.
We also use the following restriction observation.
If $K'\subseteq K$ is a subcomplex, retain precisely the pairs with both members in $K'$.
This is again a discrete gradient, certified by $g|_{K'}$.
If a pair has only one member in $K'$, that member must be its lower simplex and becomes unpaired.
Thus restriction preserves the discrete-gradient property, but it can prevent a collapse onto a prescribed subcomplex by leaving additional simplices unpaired.

\subsection{Generalized gradients and vertex refinement}
\label{app:vertex-refinement}

For nonempty simplices $P\subseteq Q$, the interval
\[
    [P,Q]=\{\sigma:P\subseteq\sigma\subseteq Q\}
\]
consists of the faces of $Q$ containing $P$.
It is a singleton when $P=Q$.
A \emph{generalized discrete gradient} is a partition $\mathcal V$ of the simplices into such intervals, together with a function $h:K\to\mathbb R$ satisfying
\[
    h(\tau)\le h(\sigma),
    \qquad
    h(\tau)=h(\sigma)
    \quad\Longleftrightarrow\quad
    \tau\text{ and }\sigma\text{ lie in the same interval}
\]
for every proper face relation $\tau\subsetneq\sigma$.
In particular, $h$ is constant on each interval and strictly increases along face relations joining different intervals.
An interval partition alone does not assert this ordering property.

\begin{proposition}[Vertex refinement]
\label{prop:app-vertex-refinement}
Let $\mathcal V$ be a generalized discrete gradient.
For each non-singleton interval $[P,Q]$, choose a vertex $v\in Q\setminus P$ and form the pairs
\[
    (\sigma,\sigma\cup\{v\}),
    \qquad
    P\subseteq\sigma\subseteq Q\setminus\{v\}.
\]
These pairs form a discrete gradient whose unpaired simplices are the singleton intervals of $\mathcal V$.
\end{proposition}

\begin{figure}[t]
    \centering
    \includegraphics[width=0.9\linewidth]{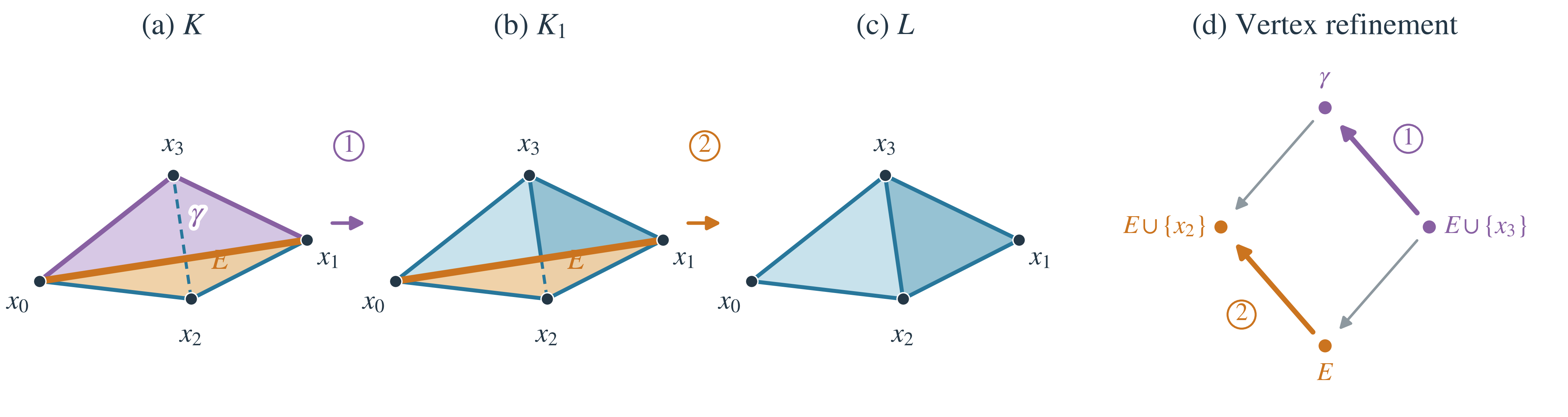}
    \caption{
    Vertex refinement and the Gradient Collapsing Theorem, recalled in
    Proposition~\ref{prop:app-vertex-refinement} and
    Theorem~\ref{thm:app-gradient-collapse};
    see also~\cite[Section~2.2 and Theorem~2.1]{bauer2017morse}.
    Let $E=\{x_0,x_1\}$ and $\gamma=\{x_0,x_1,x_2,x_3\}$.
    (a) $K$ is the filled tetrahedron $\gamma$ together with all its faces.
    Its facet $E\cup\{x_3\}$ is free, so removing this facet together with $\gamma$ gives $K_1$.
    (b) The edge $E$ is now free in $E\cup\{x_2\}$ so removing this second pair gives $L$.
    (c) The subcomplex $L$ consists of the two blue triangles and their faces, obtained after the two collapses.
    (d) Choosing $x_2$ refines the interval
    $[E,\gamma]=K\setminus L$ into two pairs.
    Colored arrows point from the lower to the upper member of each pair.
    The orange pair cannot be removed first because $E$ is the edge between two triangles in $K\setminus L$.
    Thus the two pairs are removed in the sequence $K\searrow K_1\searrow L$.
    }
    \label{fig:vertex-refinement-collapse}
\end{figure}

This is the vertex refinement described by Bauer--Edelsbrunner~\cite[Section~2.2]{bauer2017morse}.
Every simplex in a non-singleton interval belongs to exactly one pair: remove $v$ if it is present, and add $v$ otherwise.
The partner remains in the interval because $v\notin P$.

In this paper, the Delaunay fibers $[E_\phi,\gamma_\phi]$ form a generalized discrete gradient of the Alpha radius function, equivalently of its square~\cite[Corollary~4.6]{bauer2017morse}.
Choosing $v_\phi\in\gamma_\phi\setminus E_\phi$ therefore gives the vertex refinement used in the main text.
The refinement is supplied by the Alpha fiber structure.
The geometric identity
\[
    \fF(\gamma_\phi\setminus\{v_\phi\})
    =\fF(\gamma_\phi)
\]
ensures that the top pair enters Flood simultaneously when $v_\phi$ is chosen as in Proposition~\ref{cor:facets}.
It does not assert simultaneous entry for every pair in that fiber.
The following comes from~\cite[Theorem~2.2]{bauer2017morse}, originally in~\cite{FORMAN199890}.
\begin{theorem}[Generalized Gradient Collapsing Theorem]
\label{thm:app-generalized-collapse}
Let $\mathcal V$ be a generalized discrete gradient on a finite simplicial complex $K$, and let $L\subseteq K$ be a subcomplex.
If $K\setminus L$ is a union of whole non-singleton intervals of $\mathcal V$, then $K\searrow L$.
\end{theorem}

\end{document}